\documentclass[12pt,a4paper,reqno]{amsart}

\usepackage[english]{babel}
\usepackage[utf8]{inputenc}

\usepackage[headings]{fullpage}
\usepackage{amssymb,mathtools}
\usepackage{xcolor}
\usepackage{tikz}
\usepackage{pgfplots}
\pgfplotsset{compat=1.18}
\usepgfplotslibrary{fillbetween}
\usepackage[colorlinks,allcolors=blue]{hyperref}

\DeclareMathOperator{\Aff}{Aff}

\DeclareMathOperator{\diag}{diag}
\DeclareMathOperator{\Aut}{Aut}

\DeclareMathOperator{\GL}{GL}
\DeclareMathOperator{\grad}{grad}
\DeclareMathOperator{\Id}{Id}

\DeclareMathOperator{\spann}{span}

\newcommand{\mbb}{\mathbb}
\newcommand{\mf}{\mathfrak}
\newcommand{\mrm}{\mathrm}

\theoremstyle{plain}
\newtheorem{theorem}{Theorem}[section]
\newtheorem{corollary}[theorem]{Corollary}
\newtheorem{lemma}[theorem]{Lemma}
\newtheorem{proposition}[theorem]{Proposition}

\theoremstyle{remark}
\newtheorem{remark}[theorem]{Remark}

\numberwithin{equation}{section}

\begin{document}

\title{Para-Hermitian geometry on the Lie group of the real hyperbolic space}

\author{Yamile Godoy}
\address{CIEM-CONICET and FaMAF, Universidad Nacional de Córdoba. Av.\ Medina Allende s/n, 5000 Córdoba, Argentina.}
\email{\href{mailto:yamile.godoy@unc.edu.ar}{yamile.godoy@unc.edu.ar}}

\author{Silvio Reggiani}
\address{Conicet and Universidad Nacional de Rosario, ECEN-FCEIA,
Departamento de Ma\-te\-má\-ti\-ca. Av. Pellegrini 250, 2000
Rosario, Argentina.}
\email{\href{mailto:reggiani@fceia.unr.edu.ar}{reggiani@fceia.unr.edu.ar}}
\urladdr{\url{http://www.fceia.unr.edu.ar/~reggiani}}

\date{\today}

\thanks{Supported by CONICET. Partially supported by SecyT-UNC, SeCyT-UNR and ANPCyT}



\begin{abstract}
Let $G$ be the simply connected solvable Lie group acting simply transitively on the real hyperbolic space of dimension $2n$. In this article, we give the classification of left-invariant para-Hermitian structures on $G$ up to para-holomorphic equivalence. We prove that all these structures belong to Gadea-Masqué class $\mathcal W_4 \oplus \mathcal W_8$ and are conformally equivalent to the flat para-Kähler metric on an open set of $\mathbb R^{n,n}$. As an application, we explicitly integrate the associated para-magnetic flows and study their global dynamics.
\end{abstract}

\maketitle

\section{Introduction}

The study of (almost) para-complex geometry dates back to the 1950s in the work of P.\ Libermann \cite{libermannStructuresPresqueParacomplexes1952,libermannProblemeDequivalenceCertaines1954}. Serving as a counterpart to complex geometry, this subject has attracted considerable interest in mathematical physics, with applications to classical mechanics and bi-Lagrangian systems \cite{cruceanuSurveyParacomplexGeometry1996}, Euclidean supersymmetry \cite{cortesSpecialGeometryEuclidean2004,cortesSpecialGeometryEuclidean2005}, neutral-signature integrable systems \cite{ooguriGeometry2Strings1991,barrettKlenianGeometry21994,dunajskiSolitonsInstantonsTwistors2024}, and double field theory \cite{vaismanGeometryDoubleField2012,vaismanDoubleFieldTheory2013,freidelMetastringTheoryModular2015,marottaParaHermitianGeometryDualities2019}.

When the (almost) para-complex manifold is equipped with a compatible neutral pseudo-Riemannian metric, we obtain an (almost) para-Hermitian structure. para-Her\-mi\-tian geometry exhibits many analogies with Hermitian geometry, alongside several notable differences. In \cite{gadeaClassificationAlmostParahermitian1991}, Gadea and Masqué establish the exact analogue of the celebrated Gray-Hervella classification (into sixteen classes) for almost para-Hermitian manifolds, based on the covariant derivative of the fundamental $2$-form. Among these distinguished classes is, of course, the para-Kähler one. In particular, any para-Kähler manifold naturally carries a symplectic structure; consequently, it can be identified with a bi-Lagrangian manifold (that is, a symplectic manifold endowed with two transverse integrable Lagrangian distributions; see \cite{etayoGeometryBiLagrangianManifold2006}).

Almost para-Hermitian structures have been widely studied on homogeneous spaces (for instance, in \cite{alekseevskyHomogeneousParaKahlerEinstein2009,kaneyukiParacomplexStructuresAffine1985} and the references therein) and on Lie groups, where the attention is directed to left-invariant structures (see \cite{andradaProductStructuresFour2005,calvarusoAlmostParacomplexStructures2018,olszakLeftInvariantParaHermitian2000,freibertTorsionFreeHStructuresAlmost2026} among many others). A para-Kähler manifold naturally leads to the study of the para-magnetic flow (see, for instance, \cite{jleliMagneticCurvesFlat2015}). In general, para-magnetic geodesics are difficult to compute explicitly, so one usually focuses on describing their dynamical properties, as in the case of ordinary geodesics.

This article is devoted to the study of left-invariant para-Hermitian structures on $S_{\mrm{hy}}(2n)$, that is, the simply connected solvable Lie group acting simply transitively on the real hyperbolic space of dimension $2n$. Notice that, due to its large automorphism group, the Lie group $S_{\mrm{hy}}(n)$ is one of the few simply connected Lie groups of dimension $n$, along with $\mbb R^{n}$ and $\mrm{Heis} \times \mbb R^{n - 3}$, admitting only one left-invariant Riemannian metric up to isometric automorphism and scaling \cite{milnorCurvaturesLeftInvariant1976,lauretDegenerationsLieAlgebras2003,kodamaSpaceLeftinvariantMetrics2011}. The pseudo-Riemannian setting is more involved: for example, when $n$ is sufficiently large, $\mrm{Heis} \times \mbb R^{n-3}$ admits up to $21$ left-invariant metrics of a given signature up to automorphism and scaling \cite{kondoClassificationLeftinvariantPseudoRiemannian2022,kondoClassificationLeftinvariantLorentzian2023}. In our case, $S_{\mrm{hy}}(2n)$ admits three distinct left-invariant pseudo-Riemannian metrics of neutral signature up to isometric automorphism and scaling, each of constant sectional curvature~\cite{kuboModuliSpacesLeftinvariant2016}.

The structure of the article is the following. In Section~\ref{sec:preliminaries}, we introduce the basic definitions and review the Gadea-Masqué classification in the left-invariant setting. In Section~\ref{sec:para-complex-Shy2n}, we classify all left-invariant para-complex structures on $S_{\mrm{hy}}(2n)$ up to equivalence, compute all compatible neutral metrics, and derive the classification of left-invariant para-Hermitian structures on $S_{\mrm{hy}}(2n)$ up to para-holomorphic isometry (cf.\ Theorem~\ref{thm:equiv-para-holomorph} and Corollary~\ref{cor:classification-para-Hermitian}). Next, we show that every left-invariant para-Hermitian structure $(J, g)$ on $S_{\mrm{hy}}(2n)$ belongs to the Gadea-Masqué class $\mathcal{W}_4 \oplus \mathcal{W}_8$ and is conformally equivalent to a flat para-Kähler structure $(J, g')$ where $g'$ is not left-invariant (cf.\ Theorem~\ref{thm:conformal-parakahler}); in particular, $S_{\mrm{hy}}(2n)$ admits no left-invariant para-Kähler structures. Finally, in Section~\ref{sec:magnetic_flow}, we study the para-magnetic flow associated with $(J, g')$, showing that it corresponds to a non-constant magnetic flow on an open subset of $\mbb R^{n,n}$ that can be integrated explicitly via hidden symmetries, and we use its asymptotic behavior and maximal domains to establish global non-equivalence among locally equivalent structures.

\section{Preliminaries on para-Hermitian geometry}
\label{sec:preliminaries}

\subsection{Almost para-Hermitian structures and Gadea-Masqué classes}
\label{sec:gadea-masque-classes}

Let $G$ be a Lie group of dimension $2n$ and let $\mf g$ be its Lie algebra. We fix a basis $\mathcal B = \{e_0, \ldots, e_{2n-1}\}$ of $\mf g$ and a left-invariant metric $g$ of neutral signature on $G$, which we will identify with an inner product of the same signature on $\mf g$. Let us denote by $(g_{ij})$ the matrix of $g$ in the basis $\mathcal B$, and by $(g^{ij})$ its inverse matrix.

An left-invariant almost para-complex structure on $G$ is a left-invariant tensor field $J$ such that $J^2 = \Id$ and the eigenbundles associated with the eigenvalues $\pm 1$ have the same rank. At the Lie algebra level, $J$ is identified with a linear map $J : \mf g \to \mf g$ satisfying $J^2 = \Id_{\mf g}$ and $\operatorname{tr}(J) = 0$. Let $\mf g_{\pm}$ be the eigenspaces corresponding to the $\pm 1$-eigenvalues of $J$. By definition, $\mf g = \mf g_+ \oplus \mf g_-$ and $\dim \mf g_+ = \dim \mf g_- = n$.

If the metric satisfies $g(JX, JY) = -g(X, Y)$ for all $X, Y \in \mf g$, we say that $(J, g)$ is a left-invariant almost para-Hermitian structure. This compatibility condition implies that the subspaces $\mf g_\pm$ are totally isotropic. Let $\pi_\pm = \frac{1}{2} (\Id_{\mf g} \pm J)$ be the projections onto $\mf g_\pm$. We can decompose every $X \in \mf g$ as $X = X^+ + X^-$, where $X^\pm = \pi_\pm X$. The fundamental $2$-form $\omega$ associated with $J$ is defined by
\begin{equation*}
  \omega(X, Y) = g(JX, Y), \qquad X, Y \in \mf g.
\end{equation*}

Next, we recall the left-invariant version of the Gadea-Masqué classification \cite{gadeaClassificationAlmostParahermitian1991} (the analogue of the Gray-Hervella classes in the almost para-Hermitian setting). Let $\phi = \nabla \omega$, where $\nabla$ denotes the Levi-Civita connection of $g$. So,
\begin{equation*}
  \phi(X, Y, Z) = g((\nabla_X J)Y, Z), \qquad X, Y, Z \in \mf g.
\end{equation*}
It is known that $\phi$ takes values in the vector space
\begin{equation*}
  W = \{\alpha \in \mf g^* \otimes \mf g^* \otimes \mf g^* : \alpha(X, Y, Z) = - \alpha(X, Z, Y) = \alpha(X, JY, JZ) \}.
\end{equation*}
Moreover, $W$ decomposes into $\GL(\mf g)$-invariant subspaces as
\begin{equation*}
  W = \underbrace{(\mf g_{+}^* \otimes \Lambda^2 \mf g_{+}^*)}_{W_1 \oplus W_2} \oplus \underbrace{(\mf g_{+}^* \otimes \Lambda^2 \mf g_{-}^*)}_{W_3 \oplus W_4} \oplus \underbrace{(\mf g_{-}^* \otimes \Lambda^2 \mf g_{+}^*)}_{W_5 \oplus W_6} \oplus \underbrace{(\mf g_{-}^* \otimes \Lambda^2 \mf g_{-}^*)}_{W_7 \oplus W_8}.
\end{equation*}

The subspaces $W_1, \ldots, W_8$ are irreducible and are defined as follows:
\begin{align*}
  W_1 &= \{\alpha \in W: \alpha(X, Y, Z) = \alpha(X^+, Y^+, Z^+) = -\alpha(Y^+, X^+, Z^+)\} \simeq \Lambda^3 \mf g_+^*, \\
  W_2 &= \left\{\alpha \in W : \alpha(X, Y, Z) = \alpha(X^+, Y^+, Z^+) \text{ and } \mathop{\mathfrak S}_{X^+, Y^+, Z^+} \, \alpha(X^+, Y^+, Z^+) = 0\right\}, \\
  W_3 &= \left\{\alpha \in W: \alpha(X, Y, Z) = \alpha(X^+, Y^-, Z^-) \text{ and } \sum_{i, j} g^{ij} \alpha(e_i^+, e_j^-, Z^-) = 0\right\}, \\
  W_4 &= \{\alpha \in W: \alpha(X, Y, Z) = \alpha(X^+, Y^-, Z^-) = \beta(Y^-)g(X^+, Z^-) - \beta(Z^-)g(X^+, Y^-) \\
	& \hspace{1.9pc}\text{for some } \beta \in \mf g_-^*\}.
\end{align*}
Notice that for $\alpha \in W_4$, the $1$-form $\beta$ can be uniquely computed as
\begin{equation*}
  \beta(Z^-) = \frac{1}{1-n} \sum_{i, j} g^{ij} \alpha(e_i^+, e_j^-, Z^-).
\end{equation*}
The classes $W_5, \ldots, W_8$ are defined exactly as $W_1, \ldots, W_4$, but interchanging $\mf g_+$ with $\mf g_-$ and $\pi_+$ with $\pi_-$.

We say that an almost para-Hermitian Lie group $(G, J, g)$ is of class $\mathcal W_i$, $\mathcal W_i \oplus \mathcal W_j$, etc., if its corresponding tensor $\phi$ belongs to $W_i$, $W_i \oplus W_j$, etc. The following result is known.

\begin{proposition}
  [cf.\ \cite{gadeaClassificationAlmostParahermitian1991}] \label{prop:gadea-masque}
  Let $(G, J, g)$ be a left-invariant almost para-Hermitian structure. The following conditions are equivalent:
  \begin{enumerate}
    \item $(J, g)$ is a para-Hermitian structure (i.e., the para-complex structure $J$ is integrable).
    \item The eigenspaces $\mf g_\pm$ are Lie subalgebras of $\mf g$.
    \item $(G, J, g)$ is of class $\mathcal W_3 \oplus \mathcal W_4 \oplus \mathcal W_7 \oplus \mathcal W_8$.
  \end{enumerate}
\end{proposition}

If $(G, J, g<)$ is a para-Hermitian Lie group, the notation $\mf g = \mf g_+ \bowtie \mf g_-$ will be used sometimes.

\subsection{Equivalence of para-Hermitian structures}

Left-invariant structures on a Lie group $G$ are usually classified up to a natural action of the automorphism group $\Aut(\mf g)$ of its Lie algebra $\mf g$.

Let $\mathcal{M}$ denote the set of all inner products on $\mf g$ of a given signature (which in our case of interest will be neutral). The group of Lie algebra automorphisms $\Aut(\mf g)$ acts on $\mathcal{M}$ on the right by pull-back. Fixing a basis of $\mf g$ and identifying metrics and automorphisms with their matrix representations, two metrics $g, g' \in \mathcal{M}$ are said to be \emph{equivalent up to automorphism} if they belong to the same orbit. That is, if there exists $\varphi \in \Aut(\mf g)$ such that
\begin{equation}
  \label{eq:metric-equivalence}
  g' = \varphi^T g \varphi.
\end{equation}
Geometrically, this means that $g$ and $g'$ induce left-invariant metrics on $G$ that are isometric via a Lie group automorphism.

Similarly, two left-invariant para-complex structures $J$ and $J'$ on $\mf g$ are \emph{equivalent} if they are conjugate by a Lie algebra automorphism (notice that integrability is preserved under conjugation by automorphisms). That is, if there exists $\varphi \in \Aut(\mf g)$ such that
\begin{equation}
  \label{eq:J-equivalence}
  J' = \varphi^{-1} J \varphi.
\end{equation}

Combining these two notions, we say that two left-invariant para-Hermitian structures $(J, g)$ and $(J', g')$ on $G$ are \emph{equivalent up to automorphism} (or para-holomorphically isometric) if there exists $\varphi \in \Aut(\mf g)$ satisfying both \eqref{eq:metric-equivalence} and \eqref{eq:J-equivalence}.

In the literature, it is also standard to classify left-invariant metrics up to automorphism and scaling (see for instance, \cite{lauretDegenerationsLieAlgebras2003,kuboModuliSpacesLeftinvariant2016,kodamaSpaceLeftinvariantMetrics2011, kondoClassificationLeftinvariantPseudoRiemannian2022,kondoClassificationLeftinvariantLorentzian2023}). This corresponds to extending the action of $\Aut(\mf g)$ on $\mathcal M$ to an action of $\Aut(\mf g) \times \mathbb R^+$, where the positive real numbers act by homotheties on the metric. Since the $\mbb R^+$ factor acts trivially on the set of para-complex structures, we will say that two para-Hermitian structures $(J, g)$ and $(J', g')$ are just \emph{equivalent} if there exist $\varphi \in \Aut(\mf g)$ and $c > 0$ such that
\begin{equation*}
  J' = \varphi^{-1} J \varphi \quad \text{and} \quad g' = c \, \varphi^T g \varphi.
\end{equation*}

\section{The para-complex geometry of \texorpdfstring{$S_{\mrm{hy}}(2n)$}{Shy(2n)}}
\label{sec:para-complex-Shy2n}

Let $S_{\mrm{hy}}(n)$ be the simply connected solvable Lie group acting simply transitively on the real hyperbolic space of dimension $n$. Let $\mf s_{\mrm{hy}}(n)$ be the Lie algebra of $S_{\mrm{hy}}(n)$. We will consider the basis $\mathcal B = \{e_0, \ldots, e_{n-1}\}$ of $\mf s_{\mrm{hy}}(n)$ with non-trivial brackets given by
\begin{equation}\label{eq:shy-basis}
	[e_{0}, e_{i}] = e_{i}, \qquad i = 1, \ldots, n-1.
\end{equation}
The Lie algebra $\mf s_{\mrm{hy}}(n)$ is almost abelian and its automorphism group, in the basis \eqref{eq:shy-basis}, is given by
\begin{equation*}
	\Aut(\mf s_\mrm{hy}(n)) =
	\left\{
	\left(\begin{array}{c|ccc}
		1 & 0  & \cdots & 0 \\
		\hline
		* & * & \cdots & * \\
		\vdots & \vdots & \ddots & \vdots \\
		* & * & \cdots & * \\
	\end{array}\right) \in \GL_n(\mathbb R)
	\right\}.
\end{equation*}

\begin{proposition}\label{prop:para-complex-structure}
	Let $\mf h$ be a Lie subalgebra of $\mf s_{\mrm{hy}}(n)$. Then, $\mf h$ is abelian (and therefore, it is contained in the codimension $1$ ideal) or $\mf h \simeq \mf s_\mrm{hy}(m)$ for some $m \le n$. In particular, there are only two abstract types of para-complex structures on $\mf s_{\mrm{hy}}(2n)$: $\mf s_{\mrm{hy}}(n) \ltimes\mathbb R^n$ and $\mf s_{\mrm{hy}}(n) \bowtie \mf s_{\mrm{hy}}(n)$.
\end{proposition}

\begin{proof}
	It is straightforward (cf. \cite[Proposition 2.1]{andradaProductStructuresFour2005}).
\end{proof}

For the rest of this section we will denote $G = S_{\mrm{hy}}(2n)$ and $\mf g = \mf s_\mrm{hy}(2n)$.

\subsection{Classification of left-invariant para-Hermitian structures on \texorpdfstring{$S_\mrm{hy}(2n)$}{PDFstring}}

We called the \emph{canonical} para-complex structures $J_0$ and $J_1$ on $\mf{g}$ to the para-complex structures associated with the subalgebras $\mf g_\pm$ defined by
\begin{equation}
  \label{eq:g+g-J0}
  \begin{split}
    \mf g_{+} & = \langle e_{0}, \ldots, e_{n-1} \rangle \simeq \mf s_{\mrm{hy}}(n), \\
    \mf g_{-} & = \langle e_{n}, \ldots, e_{2n-1} \rangle \simeq \mathbb R^n
  \end{split}
\end{equation}
and
\begin{equation}
  \label{eq:g+g-J1}
  \begin{split}
    \mf g_{+} & = \langle e_{0} - e_{1}, e_{2} \ldots, e_{n} \rangle \simeq \mf s_{\mrm{hy}}(n), \\
    \mf g_{-} & = \langle e_{0} + e_{1}, e_{n+1}, \ldots, e_{2n-1} \rangle \simeq \mf s_{\mrm{hy}}(n)
  \end{split}
\end{equation}
respectively. Notice that in the basis \eqref{eq:shy-basis} these para-complex structures are given by
\begin{align*}
	J_{0} = \diag(I_{n}, -I_{n}),  && J_{1} = \diag\left(\begin{pmatrix}0 & -1 \\ -1 & 0\end{pmatrix}, I_{n-1}, -I_{n-1}\right).
\end{align*}

\begin{proposition}\label{prop:J0-J1}
	Every para-complex structure on $\mf g$ is equivalent to either $J_0$ or $J_1$.
\end{proposition}

\begin{proof}
	Let $\mf u = \langle e_1, \ldots, e_{2n-1} \rangle$ denote the codimension $1$ abelian ideal of $\mf g$. We first observe that if $\mf h$ is a subalgebra of $\mf g$ isomorphic to $\mf s_{\mrm{hy}}(n)$, then it admits a basis $\{\tilde{e}_0, \tilde{e}_1, \ldots, \tilde{e}_{n-1}\}$ satisfying $[\tilde{e}_0, \tilde{e}_i] = \tilde{e}_i$ for all $i=1, \ldots, n-1$. Since $\langle \tilde{e}_1, \ldots, \tilde{e}_{n-1}\rangle$ is an abelian subalgebra of $\mf g$, Proposition \ref{prop:para-complex-structure} implies that it is contained in $\mf u$. By rescaling $\tilde{e}_0$ if necessary, we can write $\tilde{e}_0 = e_0 + u$ for some $u \in \mf u$.

	Let $J$ be an arbitrary para-complex structure on $\mf g$ and let $\tilde{\mf g}_{\pm}$ denote its associated eigenspaces. We consider two cases according to Proposition \ref{prop:para-complex-structure}.

	Assume first that $\tilde{\mf g}_{+} \simeq \mf s_{\mrm{hy}}(n)$ and $\tilde{\mf g}_{-}$ is abelian. By the previous paragraph, there exists a basis for $\tilde{\mf g}_{+}$ of the form $\{\tilde e_0 = e_0 + u, \tilde{e}_1, \ldots, \tilde{e}_{n-1}\}$ with $u \in \mf u$, and a basis $\{\tilde{e}_n, \ldots, \tilde{e}_{2n-1}\}$ for $\tilde{\mf g}_{-}$. Now, $\{\tilde{e}_1, \ldots, \tilde{e}_{2n-1}\}$ is a linearly independent subset spanning a $(2n-1)$-dimensional abelian subalgebra, which must coincide with $\mf u$. Let $\varphi : \mf g \to \mf g$ be the linear map defined by $\varphi(\tilde e_i) = e_i$ for all $i = 0, \ldots, 2n-1$. We have that $\varphi \in \Aut(\mf g)$, since $[\tilde e_0, \tilde e_i] = [e_0, \tilde e_i] = \tilde e_i$ for $i = 1, \ldots, 2n - 1$. Thus, $\varphi \circ J = J_0 \circ \varphi$.

	Finally, assume that $\tilde{\mf g}_{\pm} \simeq \mf s_{\mrm{hy}}(n)$. In this case, we can find bases $\{e_0 + u, \tilde{e}_1, \ldots, \tilde{e}_{n-1}\}$ of $\tilde{\mf g}_{+}$ and $\{e_0 + v, \tilde{e}_n, \ldots, \tilde{e}_{2n-2}\}$ of $\tilde{\mf g}_{-}$, where $u, v$ and every $\tilde e_i$ are in $\mf u$. Since $\mf g = \tilde{\mf g}_{+} \oplus \tilde{\mf g}_{-}$, the set $\{u - v, \tilde{e}_1, \ldots, \tilde{e}_{2n-2}\}$ is a basis of $\mf u$. Let now $\varphi$ be the linear isomorphism of $\mf g$ defined by setting $\varphi(e_0 + u) = e_0 - e_1$, $\varphi(e_0 + v) = e_0 + e_1$, and $\varphi(\tilde{e}_i) = e_{i+1}$ for $i=1, \ldots, 2n-2$. As in the previous case, $\varphi \in \Aut(\mf g)$ and $\varphi \circ J = J_1 \circ \varphi$.
\end{proof}

By a direct computation, we see that the isotropy groups of the canonical para-complex structures are given by
\begin{equation*}
	\Aut(\mf g)_{J_0} = \left\{
	\varphi_0(x,A,B) \coloneqq
	\begin{pmatrix}
		1 & 0 & 0 \\
		x & A & 0 \\
		0 & 0 & B
	\end{pmatrix} :
	x \in \mbb R^{n-1}, \, A \in \GL_{n-1}(\mbb R), \, B \in \GL_n(\mbb R)
	\right\}
\end{equation*}
and
\begin{equation*}
	\Aut(\mf g)_{J_1} = \left\{
	\varphi_1(x,y,A,B) \coloneqq
	\begin{pmatrix}
		1 & 0 & 0 & 0 \\
		0 & 1 & 0 & 0 \\
		-x & x & A & 0 \\
		y & y & 0 & B
	\end{pmatrix} :
	x, y \in \mbb R^{n-1}, \, A, B \in \GL_{n-1}(\mbb R) \right\}.
\end{equation*}

It is not hard to see that, in the basis $\mathcal B$, the metrics compatible with $J_0$ and $J_1$ are, respectively,
\begin{equation*}
	\mathcal M_0 = \left\{
	g_0(P) \coloneqq
	\begin{pmatrix}
		0 & P \\
		P^T & 0
	\end{pmatrix} : P \in \GL_n(\mbb R) \right\}
\end{equation*}
and
\begin{equation*}
	\mathcal M_1 = \left\{ g_1(a,z,w,P) \in \GL_{2n}(\mathbb R) : a \in \mathbb R, \, z, w \in \mbb R^{n-1}, \, P \in M_{n-1}(\mbb R) \right\},
\end{equation*}
where $g_1$ is given by
\begin{equation*}
	g_1(a,z,w,P) \coloneqq
	\begin{pmatrix}
		a & 0 & z^T & -w^T \\
		0 & -a & z^T & w^T \\
		z & z & 0 & P^T \\
		-w & w & P & 0
	\end{pmatrix}.
\end{equation*}

\begin{theorem}
	\label{thm:equiv-para-holomorph}
	Every left-invariant para-Hermitian structure $(J, g)$ on $G$ is para-hol\-o\-mor\-phi\-cally isometric to one of the following:
	\begin{enumerate}
		\item $(J_0, g_0) = (J_0, g_0(I_n))$,
		\item $(J_1, g_{1, \lambda}) = (J_1, g_1(0, \varepsilon_{n-1}, \varepsilon_{n-1}, \operatorname{diag}(I_{n-2}, \lambda)))$, where $\lambda \in \mathbb R$ and $\varepsilon_{n-1}$ denotes the last vector of the canonical basis of $\mathbb{R}^{n-1}$.
	\end{enumerate}
\end{theorem}

\begin{proof}
	By Proposition \ref{prop:J0-J1}, we can assume that $J=J_0$ or $J=J_1$.

	For the first case, any metric in $\mathcal{M}_0$ has the form $g_0(P)$. Acting with the automorphism $\varphi_0(0, I_{n-1}, P^{-1}) \in \Aut(\mf g)_{J_0}$ yields
	\begin{equation*}
		\varphi_0(0, I_{n-1}, P^{-1})^T g_0(P) \varphi_0(0, I_{n-1}, P^{-1}) = g_0(I_n).
	\end{equation*}

	For the second case, consider a metric $g_1(a, z, w, P) \in \mathcal{M}_1$. If $a \ne 0$, we can act with an automorphism of the form $\varphi_1(x, y, I_{n-1}, I_{n-1})$ to eliminate the $a$ entry. The resulting metric is $g_1(0, \tilde z, \tilde w, \tilde P)$, which is well-defined because the non-degeneracy of the metric ensures the equation $a - 2(x^T z + y^T w + y^T P x) = 0$ always admits a solution for $x, y \in \mbb R^{n-1}$.

	Thus, we can assume the metric is of the form $g_1(0, z, w, P)$. Since $g_1(0, z, w, P) \in \GL_{2n}(\mbb R)$, we must have $z, w \neq 0$. Acting with $\varphi_1(0, 0, A, B)$ transforms the metric into $g_1(0, A^T z, B^T w, B^T P A)$. We choose $A, B \in \GL_{n-1}(\mbb R)$ such that $A^T z = \varepsilon_{n-1}$ and $B^T w = \varepsilon_{n-1}$. This reduces the metric to $g_1(0, \varepsilon_{n-1}, \varepsilon_{n-1}, \tilde P)$. Since the metric is non-degenerate, we can write $\tilde P$ in block form as $\begin{pmatrix} P_1 & u \\ v^T & \lambda \end{pmatrix}$, where $P_1 \in \GL_{n-2}(\mbb R)$, $u, v \in \mbb R^{n-2}$, and $\lambda \in \mbb R$. To diagonalize this block without affecting the $\varepsilon_{n-1}$ components, we act with an automorphism $\varphi_1(0, 0, A, B)$ with $A, B \in \Aff(n - 2) \subset \GL_{n-1}(\mbb R)$, that is
	\begin{equation*}
		A = \begin{pmatrix} A_1 & x_1 \\ 0 & 1 \end{pmatrix}, \qquad B = \begin{pmatrix} B_1 & y_1 \\ 0 & 1 \end{pmatrix},
	\end{equation*}
	with $A_1, B_1 \in \GL_{n-2}(\mbb R)$ and $x_1, y_1 \in \mbb R^{n-2}$. Conjugating the metric by this automorphism transforms the block $\tilde P$ into
	\begin{equation*}
		\begin{pmatrix}
			B_1^T P_1 A_1 & B_1^T(P_1 x_1 + u) \\
			(y_1^T P_1 + v^T) A_1 & (y_1^T P_1 + v^T)x_1 + y_1^T u + \lambda
		\end{pmatrix}.
	\end{equation*}
	By choosing $A_1 = I_{n-2}$, $B_1 = (P_1^T)^{-1}$, $x_1 = -P_1^{-1} u$, and $y_1 = -(P_1^T)^{-1} v$, this block diagonalizes directly to $\operatorname{diag}(I_{n-2}, \tilde \lambda)$ for some $\tilde \lambda \in \mbb R$. This completes the proof.
\end{proof}

\subsection{Levi-Civita connection and sectional curvature}

It is known that every left-invariant pseudo-Riemannian metric on $G$ has constant sectional curvature (see \cite{kuboModuliSpacesLeftinvariant2016}). The specific values of the sectional curvature can be computed as follows. Let us keep the notation given in \eqref{eq:shy-basis}. Notice that, for every $X, Y \in \mf g$, we have
\begin{equation}
	\label{eq:lie_bracket_shy}
  [X, Y] = x_0 Y - y_0 X,
\end{equation}
where $x_0 = e^0(X)$ and $y_0 = e^0(Y)$. Let $g$ denote a left-invariant pseudo-Riemannian metric on $G$ as well as the corresponding inner product on $\mf g$. If $E \in \mf g$ is the metric dual of $e^0$ (i.e., $e^0 = g(E, -)$), then we can express the Lie bracket as
\begin{equation*}
  [X, Y] = g(E, X) Y - g(E, Y) X.
\end{equation*}

From the Koszul formula on left-invariant vector fields, the Levi-Civita connection is given by
\begin{equation}
	\label{eq:levi_civita-shy}
  \nabla_X Y = g(X, Y)E - g(E, Y)X, \qquad X, Y \in \mf g.
\end{equation}
In particular, $\nabla_X E = g(X, E)E - \|E\|^2 X$, where $\|E\|^2 = g(E, E)$. Using this, a standard computation shows that the curvature tensor $R_{X, Y} = \nabla_{[X, Y]} - [\nabla_X, \nabla_Y]$ is given by
\begin{equation*}
  R_{X, Y}Z = \|E\|^2 ( g(Y, Z)X - g(X, Z)Y ), \qquad X, Y, Z \in \mf g.
\end{equation*}

Recall that a plane $\Pi = \spann\{X, Y\} \subset \mf g$ is non-degenerate if and only if its Gram determinant $Q(X, Y) = g(X, X) g(Y, Y) - g(X, Y)^2$ does not vanish. For such a plane, the sectional curvature is
\begin{equation}
  \label{eq:kappa-shym}
  \kappa = \frac{g(R_{X, Y}X, Y)}{Q(X, Y)} = -\|E\|^2.
\end{equation}

If $(g_{ij})$ is the matrix representation of $g$ in the basis $\mathcal B$ and $(g^{ij})$ denotes its inverse, then
\begin{equation*}
  \|E\|^2 = g(E, E) = g^{00}.
\end{equation*}

\begin{remark}
  The vector $E$ defined above is given by $E = \sum_{j=0}^{2n-1} g^{0j} e_j$. Following the notation of Theorem \ref{thm:equiv-para-holomorph}, if $g = g_0$, then $(g_{ij}) = g_0(I_n) = (g^{ij})$ and the element $E = E_0$ is given by
  \begin{equation*}
    E_0 = e_n.
  \end{equation*}
  For the metric $g = g_{1, \lambda}$, a direct computation of the inverse matrix yields that $E = E_{1, \lambda}$ is given by
  \begin{equation*}
    E_{1, \lambda} = \frac 12 (\lambda e_0 + e_n - e_{2n-1}).
  \end{equation*}
\end{remark}

\begin{proposition}
  Following the notation of Theorem \ref{thm:equiv-para-holomorph}, the sectional curvatures of $g_0$ and $g_{1, \lambda}$ are $\kappa_0 = 0$ and $\kappa_{1, \lambda} = - \frac{\lambda}{2}$, respectively.
\end{proposition}

\begin{proof}
  It follows immediately from \eqref{eq:kappa-shym} and the previous remark.
\end{proof}

\begin{corollary}
  \label{cor:classification-para-Hermitian}
  Every left-invariant para-Hermitian structure on $G$ is equivalent to exactly one of the following four: $(J_0, g_0)$, $(J_1, g_{1, -1})$, $(J_1, g_{1, 0})$, or $(J_1, g_{1, 1})$.
\end{corollary}

\subsection{Gadea-Masqué classes and conformal para-Kähler metrics}

In this subsection, we determine the Gadea-Masqué class of invariant para-Hermitian structures on $G$. The explicit expression of the Levi-Civita connection obtained in the previous subsection allows us to compute the covariant derivative of a generic para-complex structure, without needing to distinguish between the canonical models $(J_0, g_0)$ and $(J_1, g_{1, \lambda})$.

\begin{proposition}
  \label{prop:nabla-J-generic}
  Let $(J, g)$ be a left-invariant para-Hermitian structure on $G$. If $E \in \mf g$ denotes the metric dual of $e^0$, then
  \begin{equation}
    \label{eq:nabla-J}
    (\nabla_X J)Y = g(X, JY) E - g(X, Y) JE + g(E, Y) JX - g(E, JY) X
  \end{equation}
  for all $X, Y \in \mf g$. Moreover, $(J, g)$ is of class $\mathcal W_4 \oplus \mathcal W_8$.
\end{proposition}

\begin{proof}
	From \eqref{eq:levi_civita-shy}, we have
  \begin{align*}
    \nabla_X(JY) & = g(X, JY)E - g(E, JY)X, \\
    J(\nabla_X Y) & = g(X, Y)JE - g(E, Y)JX
  \end{align*}
  for every $X, Y \in \mf g$. Since $(\nabla_X J)Y = \nabla_X (JY) - J(\nabla_X Y)$, equation \eqref{eq:nabla-J} follows.

	To verify that the associated tensor $\phi(X, Y, Z) = g((\nabla_X J)Y, Z)$ belongs to $W_4 \oplus W_8$, we evaluate it on the eigenspaces $\mf g_\pm$. Let us decompose the vector $E = E^+ + E^-$ according to the splitting $\mf g = \mf g_+ \oplus \mf g_-$, so that $JE = E^+ - E^-$. Using \eqref{eq:nabla-J} and the fact that $\mf g_\pm$ are totally isotropic, a direct evaluation on elements $X^+ \in \mf g_+$ and $Y^-, Z^- \in \mf g_-$ gives
	\begin{align*}
		\phi(X^+, Y^-, Z^-) & = g(X^+, JY^-)g(E, Z^-) - g(X^+, Y^-)g(JE, Z^-) \\
		&\quad + g(E, Y^-)g(JX^+, Z^-) - g(E, JY^-)g(X^+, Z^-) \\
		& = 2 g(E^+, Y^-)g(X^+, Z^-) - 2 g(E^+, Z^-)g(X^+, Y^-) \\
		& = \beta(Y^-) g(X^+, Z^-) - \beta(Z^-) g(X^+, Y^-),
	\end{align*}
	where $\beta \in \mf g_-^*$ is defined as $\beta(V^-) = 2g(E^+, V^-)$. This is  exactly the defining condition for the class $W_4$ given in Section \ref{sec:gadea-masque-classes}. A completely analogous computation for $\phi(X^-, Y^+, Z^+)$ recovers the condition for $W_8$, concluding that $\phi \in W_4 \oplus W_8$.
\end{proof}

From \cite{gadeaClassificationAlmostParahermitian1991}, every (locally) conformal para-Kähler manifold is in the class $\mathcal W_4 \oplus \mathcal W_8$. In order to determine if the structures from Proposition \ref{prop:nabla-J-generic}  are locally conformal para-Kähler, we analyze the exterior derivative of the fundamental $2$-form $\omega(X, Y) = g(JX, Y)$.

\begin{proposition}
  \label{prop:d-omega}
  For any left-invariant para-Hermitian structure $(J, g)$ on $G$, the fundamental form $\omega$ satisfies
  \begin{equation*}
    d\omega = -2 e^0 \wedge \omega.
  \end{equation*}
\end{proposition}

\begin{proof}
  Recall that
  \begin{equation*}
    d\omega(X, Y, Z) = -\omega([X, Y], Z) - \omega([Y, Z], X) - \omega([Z, X], Y)
  \end{equation*}
  for $X, Y, Z \in \mf g$. Using the Lie bracket formula \eqref{eq:lie_bracket_shy} into the first term, we obtain
  \begin{equation*}
    -\omega([X, Y], Z) = -e^0(X)\omega(Y, Z) + e^0(Y)\omega(X, Z).
  \end{equation*}
  Computing the cyclic sum over $X, Y, Z$ and using the skew-symmetry of $\omega$, we get
  \begin{equation*}
    d\omega(X, Y, Z) = -2 \big( e^0(X)\omega(Y, Z) + e^0(Y)\omega(Z, X) + e^0(Z)\omega(X, Y) \big),
  \end{equation*}
  which is exactly $-2 (e^0 \wedge \omega)(X, Y, Z)$.
\end{proof}

Let us consider global coordinates
\begin{equation}
  \label{eq:global-coordinates}
  (t, x_1, \ldots, x_{2n-1})
\end{equation}
on the simply connected Lie group $G \simeq \mathbb{R} \ltimes \mathbb{R}^{2n-1}$, such that the left-invariant $1$-form $e^0$ corresponds to $dt$. We can now prove that every left-invariant para-Hermitian structure on $G$ is globally conformal para-Kähler.

\begin{theorem}
  \label{thm:conformal-parakahler}
  Let $(J, g)$ be a left-invariant para-Hermitian structure on $G$. Then the conformally equivalent pseudo-Riemannian metric $g' = e^{2t}g$ is globally para-Kähler.
\end{theorem}

\begin{proof}
  Let $\omega' = e^{2t}\omega$ be the fundamental form of $(J, g')$. By Proposition \ref{prop:d-omega}, its exterior derivative is
  \begin{equation*}
    d\omega' = d(e^{2t}\omega) = e^{2t} (2 dt \wedge \omega + d\omega) = e^{2t} (2 e^0 \wedge \omega - 2 e^0 \wedge \omega) = 0.
  \end{equation*}
  Since $(J, g)$ is a para-Hermitian structure, the almost para-complex structure $J$ is integrable (its Nijenhuis tensor vanishes). Since integrability only depends on $J$ and is unaffected by conformal changes of the metric, $(G, J, g')$ is a globally defined para-Kähler manifold.
\end{proof}

\begin{corollary}
  Assume that $n \ge 2$. Then, there are no left-invariant para-Kähler structures on $G$.
\end{corollary}

\begin{proof}
  Suppose that a left-invariant structure is para-Kähler. Then $\nabla J = 0$, and consequently its associated tensor $\phi$ vanishes identically. From the proof of Proposition \ref{prop:nabla-J-generic}, we have
  \begin{equation*}
    \beta(Y^-) g(X^+, Z^-) - \beta(Z^-) g(X^+, Y^-) = 0
  \end{equation*}
  for all $X^+ \in \mf g_+$ and $Y^-, Z^- \in \mf g_-$. Since $n \ge 2$, we can choose linearly independent vectors $Y^-, Z^- \in \mf g_-$. Because the metric $g$ provides a non-degenerate pairing between the totally isotropic subspaces $\mf g_+$ and $\mf g_-$, there exists $X^+ \in \mf g_+$ such that $g(X^+, Z^-) = 1$ and $g(X^+, Y^-) = 0$. Substituting these values into the equation yields $\beta(Y^-) = 0$. Since $Y^-$ was an arbitrary non-zero vector, we deduce that $\beta = 0$ (recall that $\beta$ is an element of $\mf g_-^*$). Thus, $e^0(V^-) = g(E, V^-) = g(E^+, V^-) = \frac{1}{2}\beta(V^-) = 0$ for all $V^- \in \mf g_-$.

  An analogous argument using $\phi(X^-, Y^+, Z^+) = 0$ implies that $e^0$ also vanishes on $\mf g_+$. Therefore, $e^0 \equiv 0$ on $\mf g$, which is a contradiction.
\end{proof}

\begin{remark}
  It is worth noting that the conformal factor $e^{2t}$ required to obtain a global para-Kähler metric in Theorem \ref{thm:conformal-parakahler} is independent of both the metric $g$ and the para-complex structure $J$. Algebraically, this is a consequence of the equation $d\omega = -2e^0 \wedge \omega$, which shows that the obstruction to the para-Kähler condition is purely determined by the Lie algebra structure (specifically, by the modular character of $\mf g$). Geometrically, this conformal factor compensates for the exponential scaling of the group operations along the $\mathbb{R}$-component of the semi-direct product $G \simeq \mathbb{R} \ltimes \mathbb{R}^{2n-1}$, neutralizing the dilation of the symplectic volume.
\end{remark}

\section{Magnetic flow of the conformal para-Kähler structures}
\label{sec:magnetic_flow}

In this section, we study the magnetic flow associated with the para-Kähler structures obtained in the previous section by conformally deforming left-invariant para-Hermitian structures on $G = S_{\mrm{hy}}(2n)$.

Let $\nabla'$ be the Levi-Civita connection of the conformal metric $g' = e^{2t} g$ on $G$ given in Theorem \ref{thm:conformal-parakahler}. Then
\begin{equation*}
  \nabla'_X Y = \nabla_X Y + X(t) Y + Y(t) X - g(X, Y) \grad_g(t).
\end{equation*}
Since $dt = e^0 = g(E, -)$, combining the above equation with \eqref{eq:levi_civita-shy} we obtain
\begin{equation}
  \label{eq:conformal_nabla}
  \nabla'_X Y = g(E, X) Y, \qquad X, Y \in \mf g.
\end{equation}
In particular, the connection $\nabla'$ is left-invariant.

\begin{lemma}
  \label{lem:conformal_is_flat}
  $(G, g')$ is flat.
\end{lemma}

\begin{proof}
  Let $X, Y, Z \in \mf g$. Using \eqref{eq:conformal_nabla}, we see that $[\nabla'_X, \nabla'_Y] = 0$ and, applying \eqref{eq:lie_bracket_shy}, we get
  \begin{equation*}
    R'_{X, Y} Z = \nabla'_{[X, Y]}Z = g(E, X) \nabla'_Y Z - g(E, Y) \nabla'_X Z = 0. \qedhere
  \end{equation*}
\end{proof}

Let $(J, g)$ be a left-invariant para-Hermitian structure on $G$. According to Theorem~\ref{thm:conformal-parakahler}, $(J, g' = e^{2t} g)$ is a flat para-Kähler structure. Let us now study the \emph{para-magnetic flow}
\begin{equation}
  \label{eq:para-magnetic-eq}
  \nabla'_{\dot\gamma} \dot \gamma = J \dot \gamma
\end{equation}
associated to $(J, g')$. We use the left-invariant frame \eqref{eq:shy-basis} to write the velocity of the curve as $\dot \gamma(s) = \sum_i v_i(s) e_i|_{\gamma(s)}$. Now,
\begin{equation*}
  \nabla'_{\dot \gamma} \dot \gamma = \sum_j {\dot v}_j e_j + \sum_j v_j \nabla'_{\dot \gamma} e_j = \sum_j {\dot v}_j e_j + \sum_{i,j} v_i v_j \nabla'_{e_i} e_j.
\end{equation*}
Since
\begin{equation*}
  \sum_{i,j} v_i v_j \nabla'_{e_i} e_j = \sum_{i,j} v_i v_j g(E, e_i) e_j = \sum_{i,j} v_i v_j e^0(e_i) e_j = \sum_j v_0 v_j e_j,
\end{equation*}
we see that \eqref{eq:para-magnetic-eq} becomes
\begin{equation}
  \label{eq:para-magnetic-bis}
  \dot v + v_0 v = Jv,
\end{equation}
where $v = (v_0, v_1, \ldots, v_{2n - 1})^T$. Thus, \eqref{eq:para-magnetic-bis} depends only on $J$ and not on the original left-invariant metric.

\begin{theorem}
  \label{thm:magnetic-flow}
  The solutions to the system \eqref{eq:para-magnetic-bis}, with initial condition
  \begin{equation*}
    v(0) = (c_0, c_1, \ldots, c_{2n-1})^T,
  \end{equation*} are given as follows.
  \begin{enumerate}
    \item If $J = J_0$ and we define $f_0(s) = 1 - c_0 + c_0 e^s$, then
    \begin{equation}
      \label{eq:sols_ODE_J0}
      v_i(s) =
      \begin{cases}
        c_i e^s / f_0(s) & \text{for } i = 0, \ldots, n-1, \\
        c_i e^{-s} / f_0(s) & \text{for } i = n, \ldots, 2n-1.
      \end{cases}
    \end{equation}
    \item If $J = J_1$ and we define $f_1(s) = c_0 \sinh(s) - c_1 \cosh(s) + c_1 + 1$, then
    \begin{equation}
      \label{eq:sols_ODE_J1}
      v_i(s) =
      \begin{cases}
        (c_0 \cosh(s) - c_1 \sinh(s)) / f_1(s) & \text{for } i = 0, \\
        (c_1 \cosh(s) - c_0 \sinh(s)) / f_1(s) & \text{for } i = 1, \\
        c_i e^s / f_1(s) & \text{for } i = 2, \ldots, n, \\
        c_i e^{-s} / f_1(s) & \text{for } i = n + 1, \ldots, 2n - 1.
      \end{cases}
    \end{equation}
  \end{enumerate}
\end{theorem}

\begin{proof}
  The system \eqref{eq:para-magnetic-bis} is autonomous and its exact solutions can be derived using standard integration techniques. Although the step-by-step calculations are omitted, it is straightforward to verify that the presented functions satisfy both the differential equations and the prescribed initial conditions.
\end{proof}

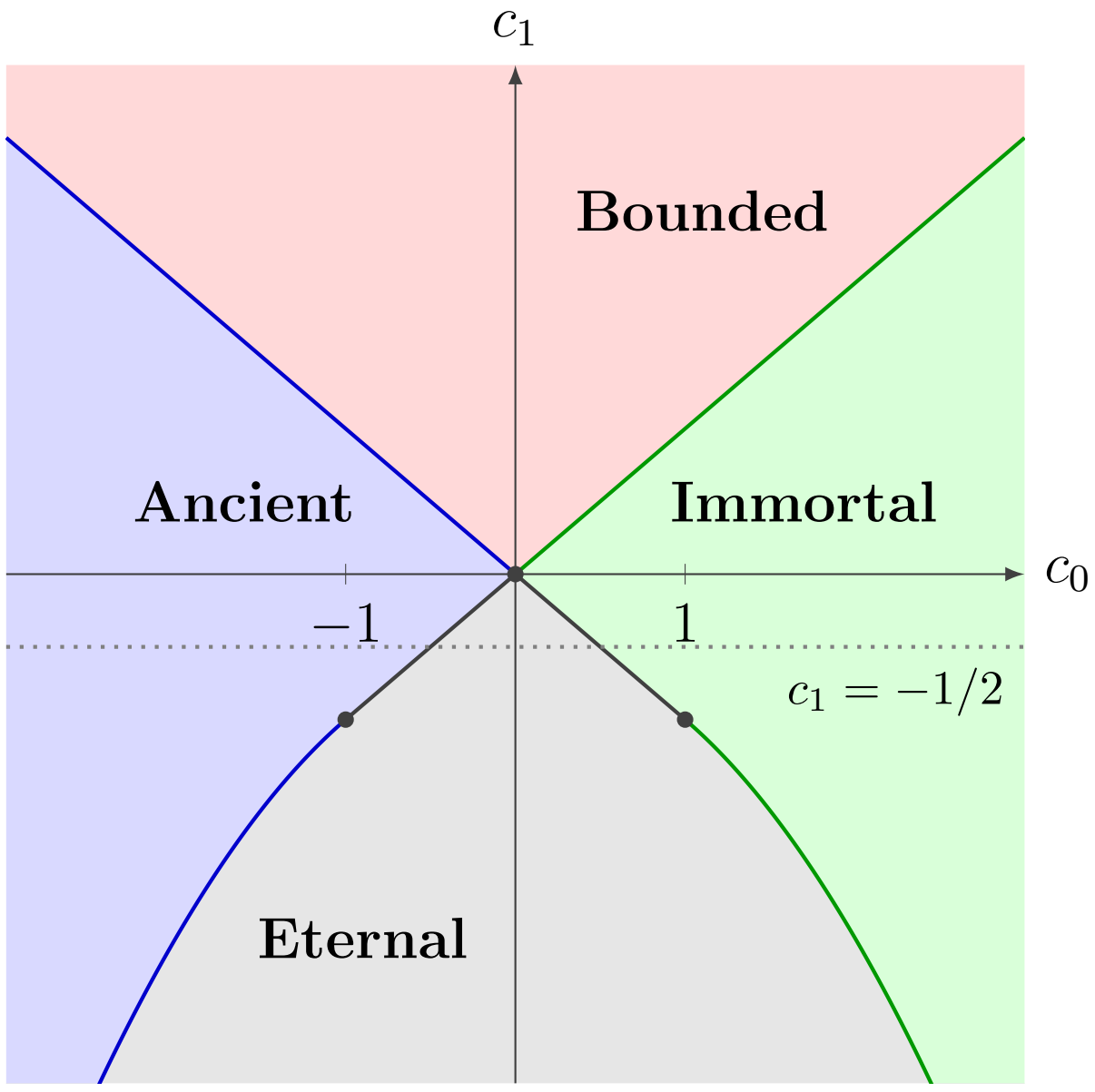
\begin{figure}[htbp]
  \centering
  \begin{tikzpicture}[
    declare function={
    h(\x) = abs(\x)<=1 ? -abs(\x) : -0.5*(\x^2+1);
    }
    ]
    \begin{axis}[
      axis lines = center,
      axis on top = true,
      axis line style = {-latex, darkgray},
      tick style = {draw=darkgray},
      xlabel = {$c_0$},
      ylabel = {$c_1$},
      xmin = -3, xmax = 3,
      ymin = -3.5, ymax = 3.5,
      domain = -3:3,
      samples = 150,
      xtick = {-1, 1},
      ytick = \empty,
      enlargelimits = false,
      width=9cm, height=9cm, 
      xlabel style={anchor=west, text=black},
      ylabel style={anchor=south, text=black}
      ]

      \addplot[name path=top, draw=none] {3.5};
      \addplot[name path=bottom, draw=none] {-3.5};
      \addplot[name path=V, draw=none] {abs(x)};
      \addplot[name path=h, draw=none] {h(x)};

      \addplot [fill=red!15] fill between[of=V and top];
      \addplot [fill=blue!15] fill between[of=h and V, soft clip={domain=-3:0}];
      \addplot [fill=green!15] fill between[of=h and V, soft clip={domain=0:3}];
      \addplot [fill=black!10] fill between[of=bottom and h];

      \addplot[thick, blue!80!black, domain=-3:0] {-x};
      \addplot[thick, blue!80!black, domain=-3:-1] {-0.5*(x^2+1)};

      \addplot[thick, green!60!black, domain=0:3] {x};
      \addplot[thick, green!60!black, domain=1:3] {-0.5*(x^2+1)};

      \addplot[thick, darkgray, domain=-1:1] {-abs(x)};

      \draw[gray, thick, dotted] (-3, -0.5) -- (3, -0.5) node[below left, text=black] {\footnotesize $c_1 = -1/2$};

      \addplot[only marks, mark=*, darkgray, mark size=1.5pt] coordinates {(0,0) (-1,-1) (1,-1)};

      \node at (1.1, 2.5) {\textbf{Bounded}};
      \node at (-1.6, 0.5) {\textbf{Ancient}};
      \node at (1.7, 0.5) {\textbf{Immortal}};
      \node at (-.9, -2.5) {\textbf{Eternal}};

    \end{axis}
  \end{tikzpicture}
  \caption{Parameter regions $(c_0, c_1)$ determining the maximal domains of the para-magnetic geodesics associated to $J_1$. The continuous colored boundaries indicate to which region the boundary points belong.}
  \label{fig:maximal-domains}
\end{figure}

\begin{remark}[Maximal domains]
  \label{rem:geodesic-domains}
  The domain of definition $(s_{\min}, s_{\max})$ of the pa\-ra-mag\-net\-ic geodesics is determined by the roots of the denominator functions $f_0(s)$ and $f_1(s)$. For $J_0$, the equation $f_0(s) = 1 - c_0 + c_0 e^s = 0$ admits at most one real root. Moreover, one can see that for the solution \eqref{eq:sols_ODE_J0},
  \begin{equation*}
    (s_{\min}, s_{\max}) =
    \begin{cases}
      (-\infty, \log(1 - 1/c_0)) & \text{if } c_0 < 0 \text{ (ancient)}, \\
      (-\infty, +\infty) & \text{if } c_0 \in [0, 1] \text{ (eternal)}, \\
      (\log(1 - 1/c_0), +\infty) & \text{if } c_0 > 1 \text{ (immortal)}.
    \end{cases}
  \end{equation*}

  For $J_1$, the equation $f_1(s) = c_0 \sinh(s) - c_1 \cosh(s) + c_1 + 1 = 0$ admits roots if and only if the associated quadratic $P(u) = (2c_1 + 1)u^2 - 2c_0 u - 1$ has a zero inside $(-1, 1)$ (via the substitution $u = \tanh(s/2)$). Observing that $P(0) = -1$ and $P(\pm 1) = 2(c_1 \mp c_0)$, the sign changes at the boundaries $u = \pm 1$ together with the discriminant $\Delta = 4(c_0^2 + 2c_1 + 1) \ge 0$ naturally determine when roots lie inside $(-1, 1)$. Specifically, introducing the continuous boundary function
  \begin{equation*}
    h(x) =
    \begin{cases}
      -|x| & \text{if } |x| \le 1, \\
      -\frac{1}{2}(x^2 + 1) & \text{if } |x| > 1,
    \end{cases}
  \end{equation*}
  the region $\Omega \subset \mathbb{R}^2$ of parameters $(c_0, c_1)$ admitting roots in $(-1, 1)$ is given by $c_1 \ge h(c_0)$, with strict inequality whenever $|c_0| \le 1$. For any $(c_0, c_1) \in \Omega$, the discriminant $\Delta$ is non-negative. Defining $u_\pm = (c_0 \pm \sqrt{c_0^2 + 2c_1 + 1}) / (2c_1 + 1)$ and their corresponding times $s_\pm = 2 \operatorname{arctanh}(u_\pm)$, the maximal domain for \eqref{eq:sols_ODE_J1} is (see Figure \ref{fig:maximal-domains} and Appendix \ref{app:maximal-domains-J1} for a detailed verification):
  \begin{equation}
    \label{eq:maximal-domains-J1}
    (s_{\min}, s_{\max}) =
    \begin{cases}
      (s_-, s_+) & \text{if } c_1 > |c_0| \text{ (strictly bounded)}, \\
      (-\infty, s_+) & \text{if } c_0 < 0, \; c_1 \le -c_0, \text{ and } (c_0, c_1) \in \Omega \text{ (ancient)}, \\
      (s_-, +\infty) & \text{if } c_0 > 0, \; c_1 \le c_0, \text{ and } (c_0, c_1) \in \Omega \text{ (immortal)}, \\
      (-\infty, +\infty) & \text{if } (c_0, c_1) \notin \Omega \text{ (eternal)}.
    \end{cases}
  \end{equation}
  Notice that in the singular case $c_1 = -1/2$, the quadratic degenerates to $-2c_0u - 1 = 0$, yielding a single root $u = -1/(2c_0)$ and thus, the domain formulas still hold if interpreted as taking the limit $c_1 \to -1/2$.
\end{remark}

\begin{remark}[Asymptotic dynamics]
  \label{rem:asymptotic-dynamics}
  It follows from \eqref{eq:g+g-J0}, \eqref{eq:g+g-J1}, and Theorem~\ref{thm:magnetic-flow} that for every left-invariant para-Hermitian structure $(J, g)$ on $G$, the stable and unstable submanifolds of the para-magnetic flow associated with the corresponding conformal para-Kähler structure are given by the left-invariant eigendistributions on $TG$ corresponding to the $+1$ and $-1$ eigenvalues of $J$, respectively. In particular, they are the two transversal integrable Lagrangian distributions with respect to the symplectic fundamental 2-form $\omega (\cdot , \cdot)=g'(J\cdot , \cdot)$ which make $G$ a bi-Lagrangian manifold.
\end{remark}

By the Darboux theorem for flat para-Kähler manifolds (cf.\ \cite{cruceanuSurveyParacomplexGeometry1996}), the para-Kähler structures induced by $J_0$ and $J_1$ with the corresponding (conformal) left-invariant metrics on $G$ are locally indistinguishable. Global equivalence is a significantly more restrictive condition, and it actually fails, as demonstrated in the following theorems.

\begin{theorem}
  \label{thm:J0-J1-nonequivalence}
  Let $g_{0}$ and $g_{1, \lambda}$ be the left-invariant metrics on $G$ given in Theorem~\ref{thm:equiv-para-holomorph}. The conformal flat para-Kähler manifolds $(G, J_0, e^{2t}g_{0})$ and $(G, J_1, e^{2t}g_{1, \lambda})$ are not equivalent via an affine diffeomorphism for any choice of $\lambda \in \mathbb{R}$.
\end{theorem}

\begin{proof}
  If $(G, J_0, e^{2t}g_{0})$ were equivalent to $(G, J_1, e^{2t}g_{1, \lambda})$, the associated para-magnetic flows would be topologically conjugate. But this is impossible since, according to Remark~\ref{rem:geodesic-domains}, the first case only admits ancient, immortal or eternal solutions, whereas the latter case also admits solutions defined on strictly bounded intervals (i.e., with two finite singularities).
\end{proof}

The fact that the dynamic is the same for a fixed $J$, it is not enough to conclude that conformal para-Kähler flat structures are always equivalent.

\begin{theorem}
  \label{thm:affine-equivalence}
  Let $g_{1, \lambda}$ be the family of left-invariant metrics on $G$ given in Theorem~\ref{thm:equiv-para-holomorph}. Two conformal flat para-Kähler manifolds $(G, J_1, e^{2t}g_{1, \lambda})$ and $(G, J_1, e^{2t}g_{1, \mu})$ are equivalent via an affine diffeomorphism if and only if $\lambda$ and $\mu$ have the same sign.
\end{theorem}

\begin{proof}
  Let $g$ be a left-invariant metric on $G$ of signature $(n, n)$. By \eqref{eq:conformal_nabla}, the Levi-Civita connection $\nabla'$ induced by the conformal metric $g' = e^{2t}g$ is given by $\nabla'_X Y = e^0(X) Y$ and thus, it is independent of $g$. In particular, all the metrics in the conformal family $e^{2t}g_{1, \lambda}$ have the exact same flat Levi-Civita connection $\nabla'$ on $G$.

  To study the global affine equivalences between these structures, we explicitly construct a global flat coordinate chart on $G$. Consider the globally $\nabla'$-parallel frame $\{\tilde{e}_i = e^{-t} e_i\}$. Indeed, using~\eqref{eq:conformal_nabla} and the fact that $dt = e^0$, for every $X \in \mathfrak{g}$, we have
  \begin{equation*}
    \nabla'_X \tilde{e}_i = X(e^{-t})e_i + e^{-t}\nabla'_X e_i = -e^{-t}X(t)e_i + e^{-t}e^0(X)e_i = 0.
  \end{equation*}

  In the global coordinates \eqref{eq:global-coordinates}, this parallel frame becomes
  \begin{equation*}
    \tilde{e}_0 = e^{-t} \frac{\partial}{\partial t}, \qquad \text{and} \qquad \tilde{e}_i = e^{-t} \left( e^t \frac{\partial}{\partial x_i} \right) = \frac{\partial}{\partial x_i}, \quad \text{for } i > 0.
  \end{equation*}

  Let us define the map $F(t, x_1, \ldots, x_{2n-1}) = (e^t, x_1, \ldots, x_{2n-1}) \eqqcolon (y_0, y_1, \ldots, y_{2n-1})$, which is a global diffeomorphism from $G$ onto the half-space $\mathcal{H} = \{(y_0, \ldots, y_{2n-1}) \in \mathbb{R}^{2n} : y_0 > 0\}$. The coordinate vector fields on $\mathcal{H}$ pull back precisely to our parallel frame: $F^*(\partial/\partial y_i) = \tilde{e}_i$ for all $i = 0, \ldots, 2n-1$. Therefore, $F$ is a global affine chart.

Through this chart, all the metrics $g'_{1, \lambda}$ are pushed forward to constant tensors on $\mathcal{H}$. We call them $\langle \cdot, \cdot \rangle _{\lambda}$. Any affine diffeomorphism of $G$ connecting two such structures pushes forward to an affine diffeomorphism of $\mathcal{H}$. Since the connection on $\mathcal{H}$ is the standard flat connection of $\mathbb{R}^{2n}$, any such map must be the restriction of an affine transformation $T$, that is, $y \mapsto T(y)=Ay + b$.

In order to preserve the half-space $\mathcal{H}$, the linear part $A$ must scale the $y_0$-coordinate by a strictly positive constant $c > 0$ (i.e., $T^*(dy_0) = c\,dy_0$). Considering the $\nabla'$-parallel vector field $\tilde{E}_{1,\lambda} = e^{-t}E_{1,\lambda}$, we have
\begin{equation}\label{dy0}
  g'_{1,\lambda}(\tilde{E}_{1,\lambda}, -) = e^t e^0 = F^*(dy_0) \,\, \, \text{and} \,\, \, g'_{1,\lambda}(\tilde{E}_{1,\lambda}, \tilde{E}_{1,\lambda}) = \lambda/2.
\end{equation}
The condition that the diffeomorphism acts as an equivalence between the structures (i.e., $(F^{-1} \circ T \circ F)^*(g'_{1,\mu}) = g'_{1,\lambda}$) implies that $T^* \langle \cdot, \cdot\rangle _{\mu}=\langle \cdot, \cdot\rangle _{\lambda}$. Now, let $V_{\lambda}$ be the vector field on $\mathcal{H}$ such that $(F^{-1})^{*}(\tilde{E}_{1,\lambda})= V_{\lambda}$. The equations in \eqref{dy0} implies that $\langle V_{\lambda} , \cdot \rangle _{\lambda}=dy_0$ and $\langle V_{\lambda} , V_{\lambda} \rangle _{\lambda}= \lambda/2$. Using the properties obtained above, we can check that $AV_{\lambda}=\frac{1}{c} V_{\mu}$ holds.  So, the previous equalities forces $c^2 \lambda = \mu$. This equation has a solution if and only if $\lambda$ and $\mu$ have the same sign.
\end{proof}

\begin{remark}
  We can use similar arguments to give an alternative proof of Theorem~\ref{thm:J0-J1-nonequivalence}. Since the affine chart $F: G \to \mathcal{H}$ pushes forward the para-complex structure $J_1$ to a constant tensor on $\mathcal{H}$, the linear part $A$ of the affine map $y \mapsto Ay + b$ preserving the half-space would satisfy, with the usual identifications, $AJ_0 = J_1 A$. These two conditions imply $\det A = 0$, which is a contradiction.
  \end{remark}

\begin{remark}
  [Para-magnetic trajectories] Notice that the affine chart $F: G \to \mathcal{H}$ defined in the proof of Theorem \ref{thm:affine-equivalence} not only trivializes the local geometry, but also completely linearizes the para-magnetic flow. In the flat coordinates $y = (y_0, \ldots, y_{2n-1})$, the Christoffel symbols vanish and equation \eqref{eq:para-magnetic-eq} reduces to the linear ODE $\ddot{y} = J \dot{y}$. Using $J^2 = I$, the trajectories are explicitly parameterized by $y(s) = y(0) + J(e^{sJ} - I)\dot{y}(0)$. The solutions in $G$ are simply recovered by the inverse map $\gamma(s) = F^{-1}(y(s))$.
\end{remark}

\appendix

\section{Maximal domains for \texorpdfstring{$J_1$}{J1}}
\label{app:maximal-domains-J1}

In this appendix we provide, for the sake of self-completeness, an elementary argument to check the correctness of \eqref{eq:maximal-domains-J1}. We keep the notation of Remark \ref{rem:geodesic-domains}:
\begin{align*}
  P(u) = (2 c_1 + 1) u^2 - 2 c_0 u - 1, && \Delta = 4(c_0^2 + 2 c_1 + 1)
\end{align*}
and
\begin{equation*}
  \Omega = \{(c_0, c_1) : |c_0| \le 1 \text{ and } c_1 > -|c_0|\} \cup \{(c_0, c_1) : |c_0| > 1 \text{ and } c_1 \ge -\tfrac12 (c_0^2 + 1)\}.
\end{equation*}

\begin{lemma}
  $P(u)$ has a root in $(-1, 1)$ if and only if $(c_0, c_1) \in \Omega$.
\end{lemma}

\begin{proof}
  First of all, we notice that $P(0) = -1$ and $P(\pm 1) = 2(c_1 \mp c_0)$. If $c_1 > -|c_0|$, then $P(-1) > 0$ or $P(1) > 0$ and, by continuity, $P(u)$ has a root in $(-1,0)$ or $(0, 1)$.

  Now, assume that $c_1 \le -|c_0|$ and $|c_0| \le 1$. Here $P(\pm 1) \le 0$. If $2c_1 + 1 > 0$, the convexity of $P(u)$ ensures its roots lie outside $(-1, 1)$. If $2c_1 + 1 < 0$ and the discriminant $\Delta \ge 0$, assuming $c_0 \ge 0$ by symmetry, we have $c_0^2 \le c_0$. So $c_1 \ge -\frac{1}{2}(c_0^2+1) \ge -\frac{1}{2}(c_0+1)$, which implies that the vertex $u_v = c_0 / (2c_1+1)$ satisfies $u_v \le -1$. Since the parabola opens downwards and $P(-1) \le 0$, we get $P(u) < 0$ for all $u \in (-1, 1)$. Thus, no roots exist in this region.

  Finally, assume that $c_1 \le -|c_0|$ and $|c_0| > 1$. In this region, $2c_1+1 < 0$ (the parabola opens downwards) and the vertex satisfies $|u_v| < 1$. Since $P(\pm 1) \le 0$, any real root of $P(u)$ belongs to $[-1, 1]$ (and at least one of them will be in $(-1, 1)$). So, a valid root exists if and only if $\Delta \ge 0$, which is exactly $c_1 \ge -\frac{1}{2}(c_0^2+1)$.

  Therefore, roots of $P(u)$ in $(-1, 1)$ exist precisely when $(c_0, c_1) \in \Omega$.
\end{proof}

With the region $\Omega$ established, the maximal domain for \eqref{eq:sols_ODE_J1} corresponds to the connected component of $(-1, 1) \setminus \{u : P(u) = 0\}$ containing the initial condition $u(0) = 0$. Since $P(0) = -1$, the origin is never a root. Let $u_\pm = (c_0 \pm \sqrt{c_0^2 + 2c_1 + 1}) / (2c_1 + 1)$ denote the roots of $P(u)$ whenever $\Delta \ge 0$. We consider the following cases.
\begin{itemize}
  \item Case $2c_1 + 1 > 0$ ($P(u)$ opens upwards). Since $P(0) < 0$, we have $u_- < 0 < u_+$. If $c_1 > |c_0|$, $P(\pm 1) > 0$, so both roots lie in $(-1, 1)$, yielding the strictly bounded domain $(u_-, u_+)$. If $c_0 > 0$ and $-c_0 < c_1 \le c_0$, then $P(1) \le 0$ and hence $u_+ \ge 1$, yielding the immortal domain $(u_-, 1)$. By symmetry, if $c_0 < 0$ and $c_0 < c_1 \le -c_0$, the domain is $(-1, u_+)$ (ancient).
  \item Case $2c_1 + 1 < 0$ ($P(u)$ opens downwards). For $(c_0, c_1) \in \Omega$, $\Delta \ge 0$. If $c_0 > 0$, both roots are negative and ordered $u_+ < u_- < 0$. The boundary when moving left from $0$ is $u_-$, giving the immortal domain $(u_-, 1)$. By symmetry, $c_0 < 0$ yields the ancient domain $(-1, u_+)$.
  \item Case $2c_1 + 1 = 0$. The limit $c_1 \to -1/2$ reduces to $-2c_0u - 1 = 0$, ensuring analytic continuity with the above boundaries.
\end{itemize}
In all cases where $(c_0,c_1) \notin \Omega$, the entire interval $(-1, 1)$ is root-free, giving eternal solutions.

\bibliography{references.bib}
\bibliographystyle{amsplain}

\end{document}